\documentclass[12pt,reqno]{amsart}
\usepackage{url,hyperref}
\newtheorem{theorem}{Theorem}
\title[Sharp version of Tephnadze's lemma]{Sharp version of Tephnadze's lemma\\ on some sums of roots of unity}
\author[O. Karlovych]{Oleksiy Karlovych}
\address{
Centro de Matem\'atica e Aplica\c{c}\~oes\\
Departamento de Matem\'atica\\
Faculdade de Ci\^encias e Tecnologia\\
Universidade Nova de Lisboa\\
Quinta da Torre\\
2829--516 Caparica\\
Portugal} \email{oyk@fct.unl.pt}
\begin{document}
\begin{abstract}
For $m\in\{2,3,\dots\}$ and $q\in\{0,\dots,m-1\}$, consider the following
sums of roots of unity:
\[
\Lambda_m(q):=\frac{1}{m}\sum_{j=0}^{m-1}\left|\sum_{k=1}^{q}
\exp\left(\frac{2\pi ijk}{m}\right)\right|.
\]
Recently, Tephnadze obtained the following estimate for these sums:
$\Lambda_m(q)\le C_T\ln(1+\min\{q,m-q\})$
with the constant $C_T=3.50$. We prove that the above inequality
holds with the best possible constant $C_{\rm opt}=2/\ln 2\approx 2.89$.
\end{abstract}
\maketitle
\section{Introduction}
Estimates of sums of roots of unity naturally arise in the study of 
Lebesgue constants for dyadic systems. Recently, Tephnadze \cite{T26}
estimated Lebesgue constants for the Vilenkin system. In the course of
the proof, he obtained the upper bound for the sums of roots of unity defined for
$m\in\{2,3,\dots\}$ and $q\in\{0,\dots,m-1\}$ by
\[
\Lambda_m(q):=\frac{1}{m}\sum_{j=0}^{m-1}\left|\sum_{k=1}^{q}
\exp\left(\frac{2\pi ijk}{m}\right)\right|,
\]
where $i=\sqrt{-1}$.
Namely, he proved that
\[
\Lambda_m(q)\le C_T\ln(1+\min\{q,m-q\}),
\quad\text{where}\quad C_T=7/2
\]
(see \cite[Lemma~3.1]{T26}). The main result of this note is the following
sharp version of the above estimate.
\begin{theorem}\label{th:main}
If $m\in\{2,3,\dots\}$, $q\in\{0,\dots, m-1\}$, $d=\min\{q,m-q\}$, then
\[
\Lambda_m(q)\le \frac{2}{\ln 2}\ln (1+d).
\]
The constant $C_{\rm opt}=2/\ln 2$ in the above inequality is best possible.
\end{theorem}
The upper estimate is proved in Section~\ref{sec:upper-estimate}.
The optimality of the constant $C_{\rm opt}=2/\ln 2$ is established in
Section~\ref{sec:optimality}. We believe that Theorem~\ref{th:main}
can be used for sharpening the upper estimate in \cite[Theorem~1]{T26}.
\section{Upper estimate}\label{sec:upper-estimate}
If $q = 0$,  then the inner sum in $\Lambda_m(q)$ is empty and $d = 0$.
Therefore, 
\[
\Lambda_m(0) = 0 = 2\log_2(1+0)=\frac{2}{\ln 2}\ln (1+0).
\]

Suppose $q\in\{1,\dots, m-1\}$. Then $1 \le d \le \frac{m}{2}$. 
Separating the $j = 0$ term gives
\[
\Lambda_m(q) 
= 
\frac{q}{m} + \frac{1}{m}\sum_{j=1}^{m-1}
\left|\sum_{k=1}^{q} \exp\left(\frac{2\pi i j k}{m}\right)\right|.
\]
For each $1 \le j \le m-1$, let $\omega_j = \exp\left(\frac{2\pi i j}{m}\right) \ne 1$. 
Because $\sum_{k=1}^{m} \omega_j^k = 0$, we have
\[
\left|\sum_{k=1}^{q} \omega_j^k\right| 
= 
\left|\sum_{k=q+1}^{m} \omega_j^k\right| 
= 
\left|\sum_{k=1}^{m-q} \omega_j^k\right|,
\]
so we may replace $q$ with $d = \min\{q, m-q\}$ in $\Lambda_m(q)$:
\begin{equation}\label{eq:estimate-1}
\Lambda_m(q) 
= 
\frac{q}{m} + \frac{1}{m}\sum_{j=1}^{m-1}
\left|\sum_{k=1}^{d} \omega_j^k\right|.
\end{equation}
We estimate each term  $\left\vert{}\sum_{k=1}^{d} \omega_j^k\right\vert{}$ 
in two different ways. By the triangle inequality, 
\[
\left|\sum_{k=1}^{d} \omega_j^k\right| \le d.
\]
By the geometric sum formula,
\[
\left|\sum_{k=1}^{d} \omega_j^k\right| 
= 
\frac{|\omega_j^d - 1|}{|\omega_j - 1|} 
= 
\frac{|\sin(\pi j d / m)|}{\sin(\pi j / m)} 
\le 
\frac{1}{\sin(\pi j / m)}.
\]
Combining both bounds gives for $j\in\{1,\dots,m-1\}$,
\begin{equation}\label{eq:estimate-2}
\left|\sum_{k=1}^{d} \omega_j^k\right| \le a_j, 
\end{equation}
where 
\begin{equation}\label{eq:estimate-3}
a_j := \min\left(d, \frac{1}{\sin(\pi j/m)}\right). 
\end{equation}
Since $a_{m-j} = a_j$ and $a_j > 0$, pairing $j$ with $m-j$ yields
\begin{equation}\label{eq:estimate-4}
\sum_{j=1}^{m-1} a_j \le 2\sum_{j=1}^{\lfloor m/2 \rfloor} a_j.
\end{equation}
Notice that the equality holds when $m$ is odd; when $m$ is even, 
the middle term $a_{m/2}$ is bounded by $2a_{m/2}$.

For $1 \le j \le \lfloor m/2 \rfloor$, we have $\frac{j}{m} \in \left(0, \frac{1}{2}\right]$. 
By the Jordan inequality (which can be proved by using
the concavity of $\sin(\pi x)$ on $\left[0, \frac{1}{2}\right]$), 
\[
\sin\left(\frac{\pi j}{m}\right) \ge \frac{2j}{m}, 
\]
so, 
\begin{equation}\label{eq:estimate-5}
a_j \le \min\left(d, \frac{m}{2j}\right).
\end{equation}
Define $f(t) = \min\left(d, \frac{m}{2t}\right)$ for $t > 0$ (with $f(0) = d$). 
Since $f$ is non-increasing on $[0, \infty)$, we have 
\begin{equation}\label{eq:estimate-6}
a_j\le f(j) \le \int_{j-1}^{j} f(t)\,dt 
\end{equation}
for each $j \in\{1,\dots, \lfloor m/2 \rfloor\}$. Summing from $j = 1$ to $\lfloor m/2 \rfloor$, we get
from \eqref{eq:estimate-3}--\eqref{eq:estimate-6}
\begin{equation}\label{eq:estimate-7}
\sum_{j=1}^{m-1} a_j
\le
2\sum_{j=1}^{\lfloor m/2 \rfloor} f(j) 
\le 
2\int_{0}^{\lfloor m/2 \rfloor} f(t)\,dt 
\le 
2\int_{0}^{m/2} f(t)\,dt.
\end{equation}
Because $1 \le d \le \frac{m}{2}$, the point $\frac{m}{2d}$ lies in $\left[1, \frac{m}{2}\right]$. 
Evaluating the integral gives
\begin{align}
\int_{0}^{m/2} f(t)\,dt 
&= 
\int_{0}^{m/(2d)} d\,dt + \int_{m/(2d)}^{m/2} \frac{m}{2t}\,dt 
\nonumber\\
&= 
\frac{m}{2} + \frac{m}{2}\ln\left(\frac{m/2}{m/(2d)}\right) 
\nonumber\\
&= 
\frac{m}{2}(1 + \ln d).
\label{eq:estimate-8}
\end{align}
It follows from \eqref{eq:estimate-1}--\eqref{eq:estimate-2} and 
\eqref{eq:estimate-7}--\eqref{eq:estimate-8} that
\begin{equation}\label{eq:estimate-9}
\Lambda_m(q) \le \frac{q}{m} + \frac{2}{m}\cdot\frac{m}{2}(1 + \ln d) < 2 + \ln d.
\end{equation}
Finally, consider 
\[
g(x) := 2\log_2(1+x) - (2 + \ln x) = \frac{2}{\ln 2}\ln(1+x) - \ln x - 2,
\quad
x\ge 1.
\]
We have $g(1) = 0$ and
\[
g'(x) = \frac{2}{(1+x)\ln 2} - \frac{1}{x} = \frac{(2 - \ln 2)x - \ln 2}{x(1+x)\ln 2}.
\]
Since $\ln 2 < 1$, for all $x \ge 1$ we have 
\[
(2 - \ln 2)x - \ln 2 \ge 2(1 - \ln 2) > 0, 
\]
so $g'(x) > 0$. Thus $g(d) \ge g(1) = 0$ for all $d \ge 1$, which yields
in view of \eqref{eq:estimate-9} that
\[
\Lambda_m(q) < 2 + \ln d \le 2\log_2(1+d)=\frac{2}{\ln 2} \ln(1+d). 
\qed
\]
\section{Optimality of the constant $2/\ln 2$}\label{sec:optimality}
Suppose the inequality
\[
\Lambda_m(q)\le C\ln(1+d)
\]
holds for all $m\in\{2,3,\dots\}$ and $q\in\{0,\dots,m-1\}$. Let us 
show that 
\[
C\ge C_{\rm opt}=2/\ln 2.
\]
For $q=m-1$, we have $d=1$. It follows from \eqref{eq:estimate-1}
that 
\[
\Lambda_m(m-1)=\frac{m-1}{m}+\frac{1}{m}\sum_{j=1}^{m-1}|\omega_j|
=
\frac{2m-2}{m}=2-\frac{2}{m},
\quad
m\in\{2,3,\dots\}.
\]
Therefore,
\[
C\ge \sup_{m\in\{2,3,\dots\}}\frac{\Lambda_m(m-1)}{\ln (1+1)}
=
\sup_{m\in\{2,3,\dots\}}\frac{2-2/m}{\ln 2}=\frac{2}{\ln 2}.
\]
\subsection*{Declaration on the use of AI}
The author acknowledges the use of AI tools (AI Gemini Neon). 
All mathematical arguments and proofs in the final manuscript were 
checked and written by the author.
\subsection*{Funding}
This work is funded by national funds through the FCT – Fundação para a 
Ciência e a Tecnologia, I.P., under the scope of the projects 
UID/00297/2025 (\url{https://doi.org/10.54499/UID/00297/2025}) and 
UID/PRR/00297/2025 
(\url{https://doi.org/10.54499/UID/PRR/00297/2025}) .

\end{document}